\documentclass[12pt]{article}
\usepackage{amsmath,amssymb,amsthm,mathtools,mathrsfs,bm,microtype}
\usepackage[a4paper,margin=1in]{geometry}
\usepackage[hidelinks]{hyperref}

\numberwithin{equation}{section}

\newtheorem{theorem}{Theorem}[section]
\newtheorem{lemma}[theorem]{Lemma}
\newtheorem{proposition}[theorem]{Proposition}
\newtheorem{corollary}[theorem]{Corollary}
\theoremstyle{remark}
\newtheorem{remark}[theorem]{Remark}
\theoremstyle{definition}

\newcommand{\R}{\mathbb R}
\newcommand{\D}{\mathcal D^{1,p}(\mathbb R^N)}
\newcommand{\W}{W_0^{1,p}(\Omega)}
\newcommand{\ps}{p_s^*}
\newcommand{\Hg}{\gamma_H}
\newcommand{\Sg}{S_{\gamma,s}}
\newcommand{\cg}{c_{\gamma,s}}
\newcommand{\Qg}{Q_\gamma}
\newcommand{\Rg}{R_\gamma}

\newcommand{\gs}{\gamma^*}

\begin{document}
\title{A Jannelli-type Hardy threshold for critical Hardy-Sobolev
$p$-Laplacian problems above the first eigenvalue}

\author{Debajyoti Choudhuri\textsuperscript{a,}\thanks{Corresponding author. E-mail address: \texttt{dchoudhuri@iitbbs.ac.in}}\\[1mm]
\small\textsuperscript{a}\,Department of Mathematics, Indian Institute of Technology Bhubaneswar,\\ \small Khordha 752050, Odisha, India}
\date{}
\maketitle

\begin{abstract}
Let $\Omega\subset\R^N$ be a bounded domain containing the origin, $1<p<N$,
$0<s<p$ and $0<\gamma<\Hg=((N-p)/p)^p$. We study
\[
-\Delta_pu-\gamma |x|^{-p}|u|^{p-2}u
=\lambda |u|^{p-2}u+|x|^{-s}|u|^{p_s^*-2}u,
\qquad u\in W_0^{1,p}(\Omega),
\]
with $p_s^*=p(N-s)/(N-p)$ and $\lambda>0$ arbitrary, not one of the
cohomological eigenvalues $\lambda_k(\gamma)$ of the Hardy operator. For
$\gamma=0$ Perera and Zou proved existence when $N\ge p^2$. We show that, for
$\gamma>0$, the dimensional condition is replaced by the explicit Hardy
threshold
\[
0<\gamma\le\gamma^*(N,p):=\frac{N^{p-1}(N-p^2)}{p^p}\qquad(N>p^2),
\]
endpoint included. Equivalently, $p\,a_+(\gamma)\ge N$, where $a_+(\gamma)$ is
the far-field decay exponent of the doubly singular Hardy--Sobolev bubble.
For $p=2$ this is exactly Jannelli's threshold $\gamma\le (N-2)^2/4-1$, so the
result extends it to the quasilinear setting, to Hardy--Sobolev weights, and
to every spectral gap. The threshold does not depend on $s$. The proof keeps the
term $-\lambda|v_\varepsilon|_p^p$ in the bubble estimate. At the endpoint
$\gamma=\gamma^*$ this requires a logarithmic lower bound obtained from the
two-sided asymptotics of the extremals. We also treat the perturbed problem
with an added term $\mu|u|^{q-2}u$, which yields existence for every
$\gamma<\Hg$ in an explicit range of $q$. Finally, we explain why the resonant
case $\lambda=\lambda_k(\gamma)$ involves the smaller Hardy exponent
$a_-(\gamma)$, and leave it as open.
\end{abstract}



\section{Introduction}\label{sec:intro}

\subsection{Background}
Brezis and Nirenberg~\cite{BN} showed that the critical problem
$-\Delta u=\lambda u+|u|^{2^*-2}u$ in a bounded domain $\Omega\subset\R^N$
has a positive solution for every $\lambda\in(0,\lambda_1)$ when $N\ge4$. The
mechanism is an energy comparison. Palais--Smale sequences are compact below
the energy of one Aubin--Talenti bubble~\cite{Aubin,Talenti}. A truncated
bubble $v_\varepsilon$ concentrated at scale $\varepsilon$ is then used as a
test function. The lower-order term lowers its energy by
$\lambda|v_\varepsilon|_2^2$, and the truncation raises it. The dimension
restriction is exactly the condition under which the gain wins. For the
$p$-Laplacian, Garc\'{\i}a Azorero and Peral~\cite{GAP87} obtained the analogue
for $N\ge p^2$ and $0<\lambda<\lambda_1$. Degiovanni and Lancelotti~\cite{DL09}
extended it to $\lambda>\lambda_1$. There is no linear eigenspace decomposition
for $p\ne2$, so their argument uses the $\mathbb Z_2$-cohomological index of
Fadell and Rabinowitz~\cite{FadellRabinowitz} and the variational eigenvalues
of Perera~\cite{Perera2003}; see also~\cite{PereraSzulkin,PereraBook,PSY16}.
Perera and Zou~\cite{PereraZou} proved the corresponding result with the
Hardy--Sobolev critical term $|x|^{-s}|u|^{\ps-2}u$, $0<s<p$: there is a
nontrivial solution whenever $N\ge p^2$ and $\lambda>\lambda_1$ is not one of
the cohomological eigenvalues.

A Hardy potential $-\gamma|x|^{-p}|u|^{p-2}u$ changes this picture. For $p=2$
and $s=0$, Jannelli~\cite{Jannelli} showed that the Hardy term shifts the
dimensional threshold. For $0<\lambda<\lambda_1(\gamma)$ there is a solution
for every such $\lambda$ when $\gamma\le (N-2)^2/4-1$. For larger $\gamma$,
solutions exist only for $\lambda$ close to $\lambda_1(\gamma)$. The reason is
that the Hardy term changes the decay of the bubble at infinity. For
$p$-Laplacian problems with a Hardy term, existence below the first eigenvalue
with various lower-order perturbations was studied by Ghoussoub and
Yuan~\cite{GhoussoubYuan}, Kang~\cite{Kang2008} and Chen~\cite{Chen2015}. Their
estimates on the truncated extremals are the starting point of
Section~\ref{sec:bubble}. Le and Le~\cite{LeLe2025} obtained multiplicity for
$s=0$, $N\ge p^2$ and small $\gamma$, using the classification of entire
solutions due to Oliva, Sciunzi and Vaira. For the doubly singular entire
problem with $0<s<p$, Le~\cite{Le2024} classified all positive
$\mathcal D^{1,p}$-solutions. This gives the uniqueness and the radial shape
of the profile that we use. On the spectral side, the cohomological eigenvalues
of the Hardy operator $-\Delta_p-\gamma|x|^{-p}|\cdot|^{p-2}\cdot$ were
constructed by Medeiros, Perera and Tintarev~\cite{MPT10}, who also proved the
Palais--Smale condition for the associated constrained functional. Abstract
perturbation results for nonhomogeneous critical problems are given by
Perera~\cite{Perera2024}.

\subsection{The problem and the results}
Let $\Omega\subset\R^N$ be a bounded domain with $0\in\Omega$. Throughout,
\[
1<p<N,\qquad 0<s<p,\qquad \ps=\frac{p(N-s)}{N-p},\qquad
\Hg=\Big(\frac{N-p}{p}\Big)^p,\qquad 0<\gamma<\Hg.
\]
We consider, for $\lambda>0$, $\mu\ge0$ and $p<q<\ps$,
\begin{equation}\label{P}
\left\{
\begin{aligned}
-\Delta_pu-\gamma\frac{|u|^{p-2}u}{|x|^p}
&=\lambda |u|^{p-2}u+\mu |u|^{q-2}u+\frac{|u|^{\ps-2}u}{|x|^s}
&&\text{in }\Omega,\\
u&=0&&\text{on }\partial\Omega.
\end{aligned}\right.
\end{equation}
The main case is $\mu=0$. Put
\begin{equation}\label{Qdef}
\Qg(u)=\int_\Omega|\nabla u|^p\,dx-\gamma\int_\Omega\frac{|u|^p}{|x|^p}\,dx .
\end{equation}
By Hardy's inequality,
\begin{equation}\label{coercive}
\Big(1-\frac{\gamma}{\Hg}\Big)\|u\|^p\le\Qg(u)\le\|u\|^p,\qquad
\|u\|:=\|\nabla u\|_{L^p(\Omega)}.
\end{equation}
The sharp constant and the one-bubble energy are
\begin{equation}\label{Sdef}
\Sg=\inf_{u\in\D\setminus\{0\}}
\frac{\int_{\R^N}|\nabla u|^p-\gamma\int_{\R^N}|x|^{-p}|u|^p}
{\big(\int_{\R^N}|x|^{-s}|u|^{\ps}\big)^{p/\ps}},\qquad
\cg=\frac{p-s}{p(N-s)}\,\Sg^{(N-s)/(p-s)}.
\end{equation}
Let $0<a_-(\gamma)<(N-p)/p<a_+(\gamma)<(N-p)/(p-1)$ be the two roots of
\begin{equation}\label{roots}
f(a):=a^{p-1}\bigl(N-p-(p-1)a\bigr)=\gamma
\end{equation}
(Lemma~\ref{lem:roots}), and set
\begin{equation}\label{alphadelta}
\alpha_\gamma=p\big(a_+(\gamma)+1\big)-N>0,\qquad
\delta_\gamma=a_+(\gamma)\ps+s-N=\frac{\ps}{p}\,\alpha_\gamma .
\end{equation}
Finally, for $N>p^2$ we define the \emph{Hardy threshold}
\begin{equation}\label{gstar}
\gs=\gs(N,p):=\frac{N^{p-1}(N-p^2)}{p^p}\in(0,\Hg).
\end{equation}
The eigenvalues $0<\lambda_1(\gamma)<\lambda_2(\gamma)\le\lambda_3(\gamma)\le\cdots\to\infty$
are the cohomological eigenvalues of the Hardy operator (Section~\ref{sec:spectrum}).

\begin{theorem}\label{thm:main}
Assume $N>p^2$ and $0<\gamma\le\gs(N,p)$; equivalently, $p\,a_+(\gamma)\ge N$.
Let $\lambda>0$ with $\lambda\ne\lambda_k(\gamma)$ for all $k\ge1$. Then, for
every $\mu\ge0$ and every $q\in(p,\ps)$, problem \eqref{P} has a nontrivial
weak solution $u$ with $0<\Phi(u)<\cg$. In particular this holds for $\mu=0$.
\end{theorem}

\begin{corollary}[$p=2$]\label{cor:p2}
For $p=2$ one has $\gs(N,2)=\frac{N(N-4)}4=\big(\frac{N-2}2\big)^2-1$.
Hence, for $N\ge5$, $0<s<2$ and $0<\gamma\le (N-2)^2/4-1$, the problem
$-\Delta u-\gamma|x|^{-2}u=\lambda u+|x|^{-s}|u|^{2^*_s-2}u$ has a nontrivial
solution for every $\lambda>0$ that is not a Dirichlet eigenvalue of
$-\Delta-\gamma|x|^{-2}$.
\end{corollary}

For $p=2$ and $s=0$, the threshold in Corollary~\ref{cor:p2} is the one in
Jannelli's theorem~\cite{Jannelli} for $0<\lambda<\lambda_1(\gamma)$.
Theorem~\ref{thm:main} shows three things. The same threshold persists for
$p\ne2$ in the explicit form \eqref{gstar}. It persists in every spectral gap,
not only below $\lambda_1(\gamma)$. And it is insensitive to the Hardy--Sobolev
weight.

When $\gamma>\gs$, the gain $\lambda|v_\varepsilon|_p^p$ is too small to beat
the truncation error, and a superlinear perturbation is needed. Set
\begin{equation}\label{qstar}
q_*(\gamma):=\frac{p\,(N-\alpha_\gamma)}{N-p}=\frac{p\,[2N-p(a_+(\gamma)+1)]}{N-p}.
\end{equation}

\begin{theorem}\label{thm:pert}
Let $0<\gamma<\Hg$, $\mu>0$, and $\max\{p,q_*(\gamma)\}<q<\ps$; this range is
nonempty if and only if $a_+(\gamma)>(N-p+s)/p$. Let $\lambda>0$ with
$\lambda\ne\lambda_k(\gamma)$ for all $k$. Then \eqref{P} has a nontrivial
weak solution $u$ with $0<\Phi(u)<\cg$.
\end{theorem}

\begin{remark}[What is and is not new]\label{rem:new}
(a) The eigenvalue sequence $\lambda_k(\gamma)$ and the Palais--Smale
condition for the constrained functional are due to~\cite{MPT10}; we only use
them. The linking scheme across a gap is that of~\cite{PereraSzulkin,PereraBook,PereraZou}.

(b) The estimate behind Theorem~\ref{thm:pert} is the one of Kang~\cite{Kang2008}
and Chen~\cite{Chen2015}, who used it below $\lambda_1(\gamma)$. In
Theorem~\ref{thm:pert} it is only combined with the linking above
$\lambda_1(\gamma)$. We include it because it is the natural complement of
Theorem~\ref{thm:main} in the range $\gamma>\gs$.

(c) The content of Theorem~\ref{thm:main} is that, with \emph{no} superlinear
perturbation, the competition between the term $-\lambda|v_\varepsilon|_p^p$
and the truncation error is governed exactly by the inequality
$p\,a_+(\gamma)\ge N$. This inequality is the Hardy analogue of $N\ge p^2$ and
is equivalent to $\gamma\le\gs$. At the endpoint $\gamma=\gs$ the two terms
have the same power $\varepsilon^p$. The gain wins only through a factor
$|\log\varepsilon|$, which comes from the two-sided far-field asymptotics of
the extremal (Lemma~\ref{lem:Lp}). At $\gamma=0$ one has $a_+(0)=(N-p)/(p-1)$,
and $p\,a_+(0)\ge N$ is exactly $N\ge p^2$, so Theorem~\ref{thm:main} reduces
to the result of~\cite{PereraZou}.
\end{remark}

\subsection{Organization}
Section~\ref{sec:var} contains the variational setting and the boundedness of
Palais--Smale sequences for all $1<p<N$. Section~\ref{sec:cc} proves the
Palais--Smale condition below $\cg$. Section~\ref{sec:spectrum} recalls the
spectrum and the linking theorem, and proves the support-separation lemma.
Section~\ref{sec:bubble} contains the bubble estimates, including the
logarithmic one. Section~\ref{sec:proofs} gives the proofs.
Section~\ref{sec:remarks} discusses the resonant case and other open questions.

\section{Variational setting}\label{sec:var}

The energy functional is
\begin{equation}\label{energy}
\Phi(u)=\frac1p\Qg(u)-\frac{\lambda}{p}|u|_p^p-\frac{\mu}{q}|u|_q^q
-\frac1{\ps}\int_\Omega\frac{|u|^{\ps}}{|x|^s}\,dx,\qquad u\in\W .
\end{equation}
By the Hardy and Hardy--Sobolev inequalities, $\Phi\in C^1(\W,\R)$, and its
critical points are weak solutions of \eqref{P}. Two identities will be used
repeatedly:
\begin{align}
\Phi(u)-\frac1p\langle\Phi'(u),u\rangle
&=\mu\Big(\frac1p-\frac1q\Big)|u|_q^q+\Big(\frac1p-\frac1\ps\Big)\int_\Omega\frac{|u|^{\ps}}{|x|^s},\label{id1}\\
\Phi(u)-\frac1\ps\langle\Phi'(u),u\rangle
&=\Big(\frac1p-\frac1\ps\Big)\big(\Qg(u)-\lambda|u|_p^p\big)-\mu\Big(\frac1q-\frac1\ps\Big)|u|_q^q.\label{id2}
\end{align}
By H\"older's inequality, since $\Omega$ is bounded,
\begin{equation}\label{LpHS}
|u|_p^p=\int_\Omega\big(|x|^{-s}|u|^{\ps}\big)^{p/\ps}|x|^{sp/\ps}\,dx
\le C_\Omega\Big(\int_\Omega|x|^{-s}|u|^{\ps}\Big)^{p/\ps}.
\end{equation}

\begin{lemma}[Boundedness]\label{lem:bounded}
For every $\lambda\in\R$ and $\mu\ge0$, every Palais--Smale sequence of $\Phi$
is bounded in $\W$.
\end{lemma}

\begin{proof}
Let $\Phi(u_n)\to c$ and $\Phi'(u_n)\to0$, and write $\rho_n=\|u_n\|$. By
\eqref{id1}, both nonnegative terms on its right-hand side are bounded by
$C(1+\rho_n)$. By \eqref{LpHS},
$|u_n|_p^p\le C(1+\rho_n)^{p/\ps}$. Inserting these bounds and
\eqref{coercive} into \eqref{id2} gives
\[
\Big(\frac1p-\frac1\ps\Big)\Big(1-\frac{\gamma}{\Hg}\Big)\rho_n^p
\le C+o(1)\rho_n+C|\lambda|(1+\rho_n)^{p/\ps}+C\mu(1+\rho_n).
\]
Since $p>1$ and $p/\ps<1$, the sequence $(\rho_n)$ is bounded.
\end{proof}

\section{Compactness below the one-bubble level}\label{sec:cc}

Let $(u_n)$ be a bounded Palais--Smale sequence. Up to a subsequence,
$u_n\rightharpoonup u$ in $\W$, $u_n\to u$ in $L^r(\Omega)$ for every
$r<p^*=Np/(N-p)$, and $u_n\to u$ a.e. Put $B_\rho=B_\rho(0)$.

\begin{lemma}[Strong convergence away from the origin]\label{lem:localstrong}
For every $\rho>0$ with $\overline{B_{2\rho}}\subset\Omega$,
$\nabla u_n\to\nabla u$ in $L^p(\Omega\setminus B_{2\rho})$.
In particular $\nabla u_n\to\nabla u$ a.e. in $\Omega$, along a subsequence.
\end{lemma}

\begin{proof}
Let $\eta\in C^\infty(\R^N)$ with $0\le\eta\le1$, $\eta=0$ on $B_\rho$ and
$\eta=1$ outside $B_{2\rho}$. Test $\Phi'(u_n)\to0$ with
$\eta^p(u_n-u)\in\W$, which is bounded. On $\operatorname{supp}\eta$ the
weights $|x|^{-p}$ and $|x|^{-s}$ are bounded. Since $\ps<p^*$, we have
$u_n\to u$ in $L^p(\Omega)$ and in $L^{\ps}(\Omega)$. Hence the Hardy, $\lambda$,
$\mu$ and critical terms tested against $\eta^p(u_n-u)$ tend to $0$. So does
$p\int\eta^{p-1}(u_n-u)|\nabla u_n|^{p-2}\nabla u_n\cdot\nabla\eta$. Because
$\int\eta^p|\nabla u|^{p-2}\nabla u\cdot\nabla(u_n-u)\to0$ by weak convergence,
we obtain
\[
\int_\Omega\eta^p\big(|\nabla u_n|^{p-2}\nabla u_n-|\nabla u|^{p-2}\nabla u\big)\cdot(\nabla u_n-\nabla u)\to0 .
\]
The standard monotonicity inequalities for $\xi\mapsto|\xi|^{p-2}\xi$ (for
$p\ge2$ and for $1<p<2$) give $\nabla u_n\to\nabla u$ in
$L^p(\Omega\setminus B_{2\rho})$. A diagonal argument over $\rho=1/j$ gives the
a.e.\ convergence.
\end{proof}

By Lemma~\ref{lem:localstrong}, the three sequences of measures
$|\nabla u_n|^pdx$, $|x|^{-p}|u_n|^pdx$ and $|x|^{-s}|u_n|^{\ps}dx$ on
$\overline\Omega$ converge strongly in $L^1(\Omega\setminus B_\rho)$ for every
$\rho>0$. Hence any weak-$*$ limits have the form
\begin{equation}\label{measures}
|\nabla u|^pdx+\eta_0\delta_0,\qquad |x|^{-p}|u|^pdx+\tau_0\delta_0,\qquad
|x|^{-s}|u|^{\ps}dx+\nu_0\delta_0,
\end{equation}
with $\eta_0,\tau_0,\nu_0\ge0$; compare~\cite{Lions1,Lions2}.

\begin{lemma}[Atomic inequalities and Euler balance]\label{lem:atoms}
The atomic masses satisfy
\[
\Hg\tau_0\le\eta_0,\qquad \Sg\,\nu_0^{p/\ps}\le\eta_0-\gamma\tau_0,\qquad
\eta_0-\gamma\tau_0=\nu_0 .
\]
\end{lemma}

\begin{proof}
Let $\chi\in C_c^\infty(B_2)$, $0\le\chi\le1$, $\chi=1$ on $B_1$, and put
$\chi_\rho=\chi(\cdot/\rho)$. Write $A_\rho=B_{2\rho}\setminus B_\rho$. We use
the elementary inequality
$\big||\xi+\zeta|^p-|\xi|^p\big|\le C_p(|\xi|^{p-1}|\zeta|+|\zeta|^p)$ with
$\xi=\chi_\rho\nabla u_n$ and $\zeta=u_n\nabla\chi_\rho$. This gives
\[
\Big|\int|\nabla(\chi_\rho u_n)|^p-\int\chi_\rho^p|\nabla u_n|^p\Big|\le E_n(\rho)
:=C\|u_n\|^{p-1}\Big(\int|u_n|^p|\nabla\chi_\rho|^p\Big)^{1/p}+C\int|u_n|^p|\nabla\chi_\rho|^p .
\]
As $n\to\infty$, $E_n(\rho)\to E(\rho)$, where $u_n$ is replaced by $u$ and
$\|u_n\|$ by $\sup_n\|u_n\|$. Moreover
$\int|u|^p|\nabla\chi_\rho|^p\le C\int_{A_\rho}|x|^{-p}|u|^p\to0$ as
$\rho\to0$, so $E(\rho)\to0$.

Apply Hardy's inequality to $\chi_\rho u_n$, let $n\to\infty$ using
\eqref{measures} (the test functions $\chi_\rho^p$ are continuous with value
$1$ at $0$), and then let $\rho\to0$. This gives $\Hg\tau_0\le\eta_0$.
Applying the definition of $\Sg$ to $\chi_\rho u_n\in\D$ in the same way gives
$\Sg\nu_0^{p/\ps}\le\eta_0-\gamma\tau_0$.

Finally, test $\Phi'(u_n)\to0$ with $\chi_\rho u_n$. The cross term
$\int u_n|\nabla u_n|^{p-2}\nabla u_n\cdot\nabla\chi_\rho$ is bounded by
$E_n(\rho)$. The $\lambda$- and $\mu$-terms converge to
$\lambda\int\chi_\rho|u|^p$ and $\mu\int\chi_\rho|u|^q$, which vanish as
$\rho\to0$. Passing to the limits in the same order gives
$\eta_0-\gamma\tau_0-\nu_0=0$.
\end{proof}

\begin{lemma}[Weak limit]\label{lem:weaklimit}
$u$ is a critical point of $\Phi$ and
$\Phi(u)=\mu(\frac1p-\frac1q)|u|_q^q+(\frac1p-\frac1\ps)\int|x|^{-s}|u|^{\ps}\ge0$.
\end{lemma}

\begin{proof}
By Lemma~\ref{lem:localstrong}, $|\nabla u_n|^{p-2}\nabla u_n$ converges a.e.\
and is bounded in $L^{p'}$, so it converges weakly in $L^{p'}$ to
$|\nabla u|^{p-2}\nabla u$. Similarly, $|x|^{-(p-1)}|u_n|^{p-2}u_n$ converges
weakly in $L^{p'}$, and $|x|^{-s/(\ps)'}|u_n|^{\ps-2}u_n$ converges weakly in
$L^{(\ps)'}$, to the corresponding expressions in $u$. For
$\varphi\in C_c^\infty(\Omega)$ we have $|x|^{-1}\varphi\in L^p$ because $p<N$,
and $|x|^{-s/\ps}\varphi\in L^{\ps}$. Writing the singular terms as pairings
against these functions gives $\langle\Phi'(u),\varphi\rangle=0$. The energy
formula is \eqref{id1} with $\langle\Phi'(u),u\rangle=0$.
\end{proof}

\begin{proposition}[Subthreshold Palais--Smale condition]\label{prop:PS}
For all $\lambda\in\R$ and $\mu\ge0$, $\Phi$ satisfies $(PS)_c$ for every $c<\cg$.
\end{proposition}

\begin{proof}
Let $(u_n)$ be a $(PS)_c$ sequence. It is bounded by Lemma~\ref{lem:bounded}.
Since $u_n\to u$ in $L^q$ and the total masses converge by \eqref{measures},
identity \eqref{id1} and Lemma~\ref{lem:weaklimit} give
\[
c=\lim_n\Big[\Phi(u_n)-\tfrac1p\langle\Phi'(u_n),u_n\rangle\Big]
=\Phi(u)+\Big(\frac1p-\frac1\ps\Big)\nu_0 .
\]
If $\nu_0>0$, Lemma~\ref{lem:atoms} gives $\nu_0\ge\Sg\nu_0^{p/\ps}$, that is
$\nu_0\ge\Sg^{\ps/(\ps-p)}$. Then $c\ge(\frac1p-\frac1\ps)\Sg^{\ps/(\ps-p)}=\cg$,
a contradiction. Hence $\nu_0=0$ and $\eta_0=\gamma\tau_0\le(\gamma/\Hg)\eta_0$,
so $\eta_0=\tau_0=0$. By Lemma~\ref{lem:localstrong} and \eqref{measures},
$\|u_n\|\to\|u\|$. Uniform convexity of $\W$ then gives $u_n\to u$.
\end{proof}

\section{Hardy spectrum and linking}\label{sec:spectrum}

Let $S=\{u\in\W:\|u\|=1\}$ and
$\Rg(u)=\Qg(u)/|u|_p^p$ for $u\in\W\setminus\{0\}$. Then $\Rg$ is even,
$0$-homogeneous and continuous. Let $i(\cdot)$ denote the Fadell--Rabinowitz
cohomological index~\cite{FadellRabinowitz}. We use the following properties
(see~\cite[Proposition~2.14]{PereraBook}). Index is monotone under inclusion.
If $h:A\to B$ is odd and continuous, then $i(A)\le i(B)$; in particular the
index is invariant under odd homeomorphisms. For $k\ge1$ set
\begin{equation}\label{eigs}
\lambda_k(\gamma)=\inf\Big\{\sup_A\Rg:\ A\subset S\text{ compact, symmetric},\ i(A)\ge k\Big\}.
\end{equation}

\begin{proposition}[\cite{MPT10,PereraBook}]\label{prop:spectrum}
$0<\lambda_1(\gamma)<\lambda_2(\gamma)\le\lambda_3(\gamma)\le\cdots\to\infty$
are eigenvalues of
$-\Delta_pu-\gamma|x|^{-p}|u|^{p-2}u=\lambda|u|^{p-2}u$,
$\lambda_1(\gamma)=\inf_S\Rg$, and, whenever
$\lambda_k(\gamma)<\lambda_{k+1}(\gamma)$,
\begin{equation}\label{indexeq}
i\big(\{u\in S:\Rg(u)<\lambda_{k+1}(\gamma)\}\big)=k .
\end{equation}
\end{proposition}

\begin{proof}[Comments on the proof]
On the $C^1$ manifold $\mathcal M_\gamma=\{\Qg=1\}$ the functional
$\Psi_\gamma=1/|u|_p^p$ is even, and it satisfies the Palais--Smale condition
by~\cite{MPT10}. The radial projection
$\sigma(u)=u/\|u\|$ is an odd homeomorphism $\mathcal M_\gamma\to S$ with
$\Rg\circ\sigma=\Psi_\gamma$. Therefore \eqref{eigs} coincides with the minimax
values of $\Psi_\gamma$ on $\mathcal M_\gamma$ considered in~\cite{MPT10}. The
statements are then those of~\cite[Theorem~4.6]{PereraBook} for $\Psi_\gamma$,
transported by $\sigma$.
\end{proof}

We use the following linking theorem; see~\cite{PereraSzulkin},
\cite[Proposition~3.23]{PereraBook} and~\cite[Section~2]{PereraZou}. Let
$\pi(u)=u/\|u\|$.

\begin{theorem}\label{thm:link}
Let $\Phi\in C^1(\W,\R)$. Let $A_0,B_0\subset S$ be disjoint, closed and
symmetric, with $i(A_0)=i(S\setminus B_0)<\infty$. Assume there exist $R>r>0$
and $v\in S\setminus A_0$ such that $(1-t)u+tv\ne0$ for all $u\in A_0$ and
$t\in[0,1]$. Define
\begin{align*}
X&=\{t\,\pi((1-\tau)u+\tau v):u\in A_0,\ \tau\in[0,1],\ t\in[0,R]\},\\
A&=\{tu:u\in A_0,\ t\in[0,R]\}\cup\{R\,\pi((1-\tau)u+\tau v):u\in A_0,\ \tau\in[0,1]\},\\
B&=\{ru:u\in B_0\}.
\end{align*}
Assume $\sup_A\Phi\le\inf_B\Phi$ and $\sup_X\Phi<\infty$. Let
$\Gamma=\{g\in C(X,\W):g(X)\text{ closed},\ g|_A=\mathrm{id}\}$ and
$c=\inf_{g\in\Gamma}\sup_{g(X)}\Phi$. Then $\inf_B\Phi\le c\le\sup_X\Phi$, and
$c$ is a critical value of $\Phi$ if $\Phi$ satisfies $(PS)_c$.
\end{theorem}

\begin{lemma}[Support separation]\label{lem:support}
Let $k\ge1$ and $\lambda_k(\gamma)<\lambda<\lambda_{k+1}(\gamma)$. For all
sufficiently small $\rho>0$ there is a compact symmetric set $A_\rho\subset S$
such that
\[
i(A_\rho)=k=i\big(\{\Rg<\lambda_{k+1}(\gamma)\}\big),\qquad
\sup_{A_\rho}\Rg<\lambda,\qquad u=0\ \text{a.e. in }B_\rho\ \text{ for all }u\in A_\rho .
\]
\end{lemma}

\begin{proof}
Since $\lambda>\lambda_k(\gamma)$, definition \eqref{eigs} gives a compact
symmetric $A_0\subset S$ with $i(A_0)\ge k$ and $\sup_{A_0}\Rg<\lambda$. Let
$\theta_\rho\in C^\infty(\R^N)$ satisfy $0\le\theta_\rho\le1$,
$\theta_\rho=0$ on $B_\rho$, $\theta_\rho=1$ outside $B_{2\rho}$ and
$|\nabla\theta_\rho|\le C/\rho$. For $u\in\W$,
\[
\|\theta_\rho u-u\|^p\le C\int_{B_{2\rho}}\big(|\nabla u|^p+|x|^{-p}|u|^p\big).
\]
The right-hand side is a continuous function of $u\in\W$ (by Hardy's
inequality) and decreases to $0$ as $\rho\downarrow0$. By Dini's theorem on the
compact set $A_0$, it tends to $0$ uniformly on $A_0$. Since $\Rg$ is
continuous on $\W\setminus\{0\}$ and $A_0$ is compact, we get
$\sup_{u\in A_0}|\Rg(\theta_\rho u)-\Rg(u)|\to0$. Fix $\rho$ so small that
$\theta_\rho u\ne0$ on $A_0$ and $\sup_{A_0}\Rg(\theta_\rho\,\cdot)<\lambda$.
Set $A_\rho=\pi(\theta_\rho A_0)$. The map $u\mapsto\pi(\theta_\rho u)$ is odd
and continuous, so $i(A_\rho)\ge i(A_0)\ge k$. Also
$A_\rho\subset\{\Rg<\lambda_{k+1}\}$, whose index is $k$ by \eqref{indexeq}.
Monotonicity gives $i(A_\rho)\le k$.
\end{proof}

\section{Doubly singular bubbles}\label{sec:bubble}

\begin{lemma}[Characteristic roots and the threshold]\label{lem:roots}
Let $f$ be as in \eqref{roots}. Then $f'(a)=(p-1)a^{p-2}(N-p-pa)$, and
$f((N-p)/p)=\Hg$. Hence, for $0<\gamma<\Hg$, equation \eqref{roots} has exactly
two positive roots, with
$0<a_-<\frac{N-p}p<a_+<\frac{N-p}{p-1}$. Moreover:
\begin{enumerate}
\item[(i)] $\alpha_\gamma\ge p$ $\iff$ $p\,a_+\ge N$ $\iff$ $N>p^2$ and
$\gamma\le\gs$. Equality holds on the left if and only if $\gamma=\gs$.
\item[(ii)] $\delta_\gamma=\frac{\ps}{p}\alpha_\gamma>\alpha_\gamma$.
\item[(iii)] For $q\in(p,\ps)$, let $\beta(q)=N-q(N-p)/p$. Then
$\beta(q)<\alpha_\gamma$ $\iff$ $q>q_*(\gamma)$. Also
$q_*(\gamma)<\ps$ $\iff$ $a_+>(N-p+s)/p$, and $q_*(\gamma)\le p$ $\iff$
$\alpha_\gamma\ge p$.
\end{enumerate}
\end{lemma}

\begin{proof}
The derivative and the value at $(N-p)/p$ are direct computations. The function
$f$ increases on $(0,\frac{N-p}p)$ and decreases on $(\frac{N-p}p,\frac{N-p}{p-1})$,
with $f(0)=f(\frac{N-p}{p-1})=0$; this gives the roots.

(i) First, $\alpha_\gamma=p a_++p-N\ge p$ if and only if $pa_+\ge N$. If
$N<p^2$, then $N/p>(N-p)/(p-1)>a_+$. If $N\ge p^2$, then
$N/p\in[\frac{N-p}p,\frac{N-p}{p-1}]$, where $f$ is decreasing; hence
$a_+\ge N/p$ if and only if $\gamma=f(a_+)\le f(N/p)$. A computation gives
$f(N/p)=(N/p)^{p-1}\big(N-p-(p-1)N/p\big)=N^{p-1}(N-p^2)/p^p=\gs$. When $N=p^2$,
$\gs=0<\gamma$ is impossible.

(ii) We have $\frac{\ps}p\alpha_\gamma=\ps\big(a_+-\frac{N-p}p\big)=a_+\ps-(N-s)$,
because $\ps(N-p)/p=N-s$.

(iii) $\beta(q)<\alpha_\gamma\iff q(N-p)/p>N-\alpha_\gamma$. Next,
$q_*<\ps\iff N-\alpha_\gamma<N-s\iff\alpha_\gamma>s\iff a_+>(N-p+s)/p$. The
last equivalence is immediate.
\end{proof}

\paragraph{The extremal.}
For $0<s<p$ and $0<\gamma<\Hg$, the constant $\Sg$ is attained, and an
extremal can be chosen positive and radial~\cite{GhoussoubYuan,Kang2008}.
After scaling it by a constant, it solves
\begin{equation}\label{entire}
-\Delta_pU-\gamma|x|^{-p}U^{p-1}=|x|^{-s}U^{\ps-1}\quad\text{in }\R^N\setminus\{0\},
\qquad \Qg^{\R^N}(U)=\int_{\R^N}|x|^{-s}U^{\ps}=\Sg^{\ps/(\ps-p)}=:M .
\end{equation}
By~\cite{Kang2008,Chen2015} and the classification in~\cite{Le2024}, $U$ is
the unique positive solution up to dilations, and
\begin{equation}\label{asymp}
U(r)\asymp r^{-a_-}\ (0<r\le1),\qquad U(r)\asymp r^{-a_+}\ (r\ge1).
\end{equation}
Here $f_1\asymp f_2$ means that $c\le f_1/f_2\le C$ for positive constants
$c,C$. The calculation behind \eqref{asymp} is the following. Inserting
$U\sim r^{-a}$ in the radial form of \eqref{entire}, the Hardy-homogeneous
terms cancel exactly when $f(a)=\gamma$. Finite energy at $0$ requires
$a<(N-p)/p$, and finite energy at $\infty$ requires $a>(N-p)/p$.

\begin{lemma}[Gradient decay]\label{lem:grad}
$U'\le0$ and $|U'(r)|\le Cr^{-a_+-1}$ for $r\ge1$.
\end{lemma}

\begin{proof}
Write $\Lambda(r)=r^{N-1}|U'|^{p-2}U'$. By \eqref{entire},
$\Lambda'=-r^{N-1}\big(\gamma r^{-p}U^{p-1}+r^{-s}U^{\ps-1}\big)<0$, so the
limit $L=\lim_{r\to0}\Lambda(r)$ exists in $(-\infty,\infty]$. We claim $L=0$.
If $L\ne0$ (including $L=+\infty$), then $|U'(r)|\ge c\,r^{-(N-1)/(p-1)}$ near
$0$. Since $(N-1)/(p-1)>1$, this forces $U(r)\ge c\,r^{-(N-p)/(p-1)}$ near $0$.
This contradicts \eqref{asymp}, because $a_-<(N-p)/(p-1)$. Hence
\[
r^{N-1}|U'(r)|^{p-1}=-\Lambda(r)
=\int_0^r t^{N-1}\big(\gamma t^{-p}U^{p-1}+t^{-s}U^{\ps-1}\big)dt ,
\]
and in particular $U'\le0$. By \eqref{asymp}, the integral over $(0,1)$ is
finite. For $t\ge1$, the integrand is at most
$C\big(t^{e_1}+t^{e_2}\big)$ with $e_1=N-1-p-a_+(p-1)$ and
$e_2=N-1-s-a_+(\ps-1)$. Since $a_+<(N-p)/(p-1)$, we have $e_1>-1$. Also
$e_1-e_2=(p-s)\big(\tfrac{p\,a_+}{N-p}-1\big)>0$, because $a_+>(N-p)/p$.
Therefore $r^{N-1}|U'|^{p-1}\le C r^{e_1+1}$ for $r\ge1$, that is,
$|U'(r)|\le Cr^{-a_+-1}$.
\end{proof}

Let $U_\varepsilon(x)=\varepsilon^{-(N-p)/p}U(x/\varepsilon)$. Fix $\rho>0$
with $\overline{B_{2\rho}}\subset\Omega$, choose $\eta\in C_c^\infty(B_\rho)$
with $0\le\eta\le1$ and $\eta=1$ on $B_{\rho/2}$, and put
$v_\varepsilon=\eta U_\varepsilon$.

\begin{lemma}[Truncation errors]\label{lem:trunc}
As $\varepsilon\to0$,
\[
\Qg(v_\varepsilon)=M+O(\varepsilon^{\alpha_\gamma}),\qquad
\int_\Omega|x|^{-s}v_\varepsilon^{\ps}=M+O(\varepsilon^{\delta_\gamma}).
\]
\end{lemma}

\begin{proof}
Put $R=\rho/(2\varepsilon)$. By \eqref{asymp}, Lemma~\ref{lem:grad} and
scaling,
\[
\int_{|x|>\rho/2}\big(|\nabla U_\varepsilon|^p+|x|^{-p}U_\varepsilon^p\big)
=\int_{|y|>R}\big(|\nabla U|^p+|y|^{-p}U^p\big)\le C\int_R^\infty r^{N-1-p(a_++1)}dr=O(\varepsilon^{\alpha_\gamma}),
\]
and similarly
$\int_{|x|>\rho/2}|x|^{-s}U_\varepsilon^{\ps}=O(\varepsilon^{\delta_\gamma})$.
On $A:=B_\rho\setminus B_{\rho/2}$ we have
\[
U_\varepsilon\le C\varepsilon^{-(N-p)/p}(|x|/\varepsilon)^{-a_+}\le C_\rho\varepsilon^{\alpha_\gamma/p},
\qquad
|\nabla U_\varepsilon|\le C_\rho\varepsilon^{\alpha_\gamma/p},
\]
using $a_+-(N-p)/p=\alpha_\gamma/p$. Hence the cutoff errors on $A$,
estimated by the elementary inequality of Lemma~\ref{lem:atoms}, are
$O(\varepsilon^{\alpha_\gamma})$ for $\Qg$. Likewise
$\int_A|x|^{-s}U_\varepsilon^{\ps}=O(\varepsilon^{\alpha_\gamma\ps/p})=O(\varepsilon^{\delta_\gamma})$.
Combining these bounds with \eqref{entire} gives the claim.
\end{proof}

\begin{lemma}[Lower bounds for $L^r$ norms]\label{lem:Lp}
Let $\beta(r)=N-r(N-p)/p$ for $r\in[p,\ps)$. Then, for small $\varepsilon$,
\begin{enumerate}
\item[(a)] $|v_\varepsilon|_r^r\ge c\,\varepsilon^{\beta(r)}$ for every $r\in[p,\ps)$;
\item[(b)] if $p\,a_+=N$, then $|v_\varepsilon|_p^p\ge c\,\varepsilon^{p}|\log\varepsilon|$.
\end{enumerate}
\end{lemma}

\begin{proof}
By scaling,
$|v_\varepsilon|_r^r=\varepsilon^{\beta(r)}\int_{\R^N}\eta(\varepsilon y)^rU(y)^rdy$.
For $\varepsilon<\rho/2$ the integral is at least $\int_{B_1}U^r>0$, which
proves (a). For (b), note that $\beta(p)=p$. By the lower bound in
\eqref{asymp}, the integral is at least
$c\int_1^{\rho/(2\varepsilon)}r^{N-1-pa_+}dr=c\log\frac{\rho}{2\varepsilon}$.
\end{proof}

\begin{remark}
No upper bound on $|v_\varepsilon|_q^q$ is needed below. In particular, the
condition $q>N/a_+(\gamma)$ that appears in~\cite{Kang2008,Chen2015} and in the
previous version of this manuscript is not required for Theorem~\ref{thm:pert}.
\end{remark}

\begin{lemma}[Energy below the one-bubble level]\label{lem:lower}
There are constants $C,c_1>0$ and $\varepsilon_0>0$ such that, for $0<\varepsilon<\varepsilon_0$,
\begin{equation}\label{lowerest}
\sup_{t\ge0}\Phi(tv_\varepsilon)\le\cg+C\big(\varepsilon^{\alpha_\gamma}+\varepsilon^{\delta_\gamma}\big)
-c_1\lambda|v_\varepsilon|_p^p-c_1\mu|v_\varepsilon|_q^q .
\end{equation}
Consequently $\sup_{t\ge0}\Phi(tv_\varepsilon)<\cg$ for small $\varepsilon$,
both under the hypotheses of Theorem~\ref{thm:main} and under those of
Theorem~\ref{thm:pert}.
\end{lemma}

\begin{proof}
Write $A_\varepsilon=\Qg(v_\varepsilon)$ and
$C_\varepsilon=\int|x|^{-s}v_\varepsilon^{\ps}$, and set
$g_\varepsilon(t)=\Phi(tv_\varepsilon)$. Since $v_\varepsilon\rightharpoonup0$,
we have $|v_\varepsilon|_p,|v_\varepsilon|_q\to0$; also
$A_\varepsilon,C_\varepsilon\to M$. So $g_\varepsilon$ attains its maximum at
some $t_\varepsilon>0$. From $g_\varepsilon(t)\le\frac{2M}{p}t^p$ and
$g_\varepsilon(t_\varepsilon)\ge g_\varepsilon(1)\to(\frac1p-\frac1\ps)M=\cg$,
we get $t_\varepsilon\ge t_->0$. From
$g_\varepsilon(t)\le\frac{2M}pt^p-\frac{M}{2\ps}t^{\ps}$, we get
$t_\varepsilon\le t_+$. Therefore
\[
g_\varepsilon(t_\varepsilon)\le\max_{t\ge0}\Big(\frac{A_\varepsilon}p t^p-\frac{C_\varepsilon}{\ps}t^{\ps}\Big)
-\frac{\lambda t_-^p}{p}|v_\varepsilon|_p^p-\frac{\mu t_-^q}{q}|v_\varepsilon|_q^q .
\]
The maximum equals
$(\frac1p-\frac1\ps)\big(A_\varepsilon^{\ps}C_\varepsilon^{-p}\big)^{1/(\ps-p)}$.
By Lemma~\ref{lem:trunc}, this is $\cg+O(\varepsilon^{\alpha_\gamma})+O(\varepsilon^{\delta_\gamma})$,
which proves \eqref{lowerest}.

Under Theorem~\ref{thm:main}, $\alpha_\gamma\ge p$ and $\delta_\gamma>\alpha_\gamma$ by
Lemma~\ref{lem:roots}, and $\lambda>0$. If $\alpha_\gamma>p$, then
Lemma~\ref{lem:Lp}(a) gives $\lambda|v_\varepsilon|_p^p\ge c\varepsilon^p\gg\varepsilon^{\alpha_\gamma}$.
If $\alpha_\gamma=p$, that is $\gamma=\gs$, then Lemma~\ref{lem:Lp}(b) gives
$\lambda|v_\varepsilon|_p^p\ge c\varepsilon^p|\log\varepsilon|\gg\varepsilon^{p}$.
The $\mu$-term is nonpositive.

Under Theorem~\ref{thm:pert}, Lemma~\ref{lem:Lp}(a) gives
$\mu|v_\varepsilon|_q^q\ge c\,\varepsilon^{\beta(q)}$. Moreover
$\beta(q)<\alpha_\gamma<\delta_\gamma$ by Lemma~\ref{lem:roots}(iii), and the
$\lambda$-term is nonpositive.
\end{proof}

\section{Proofs of Theorems~\ref{thm:main} and~\ref{thm:pert}}\label{sec:proofs}

Under either set of hypotheses, Lemma~\ref{lem:lower} provides $\varepsilon>0$
with $\sup_{t\ge0}\Phi(tv_\varepsilon)<\cg$. Here $v_\varepsilon$ is
supported in $B_\rho$, and $\rho$ is chosen as in Lemma~\ref{lem:support}.
Since $\lambda\ne\lambda_k(\gamma)$ for all $k$ and $\lambda_k(\gamma)\to\infty$,
there is a unique $k\ge0$ with $\lambda_k(\gamma)<\lambda<\lambda_{k+1}(\gamma)$,
where $\lambda_0(\gamma):=0$.

\emph{Case $k=0$.} For $u\in S$, $\Qg(u)-\lambda|u|_p^p\ge(1-\lambda/\lambda_1(\gamma))\Qg(u)$.
Together with \eqref{coercive}, the Hardy--Sobolev inequality and $q,\ps>p$,
this gives $\inf_{\|u\|=r}\Phi>0$ for small $r$. Since
$\Phi(tv_\varepsilon)\to-\infty$, the mountain pass theorem gives a
$(PS)_c$ sequence with $0<c\le\sup_t\Phi(tv_\varepsilon)<\cg$.
Proposition~\ref{prop:PS} then yields a critical point at level $c$.

\emph{Case $k\ge1$.} Let $A_\rho$ be as in Lemma~\ref{lem:support}, and set
$B_0=\{u\in S:\Rg(u)\ge\lambda_{k+1}(\gamma)\}$ and $v=\pi(v_\varepsilon)$. The
sets $A_\rho$ and $B_0$ are disjoint, closed and symmetric, and
$i(A_\rho)=k=i(S\setminus B_0)$. Every $u\in A_\rho$ vanishes in $B_\rho$,
while $v\ne0$ is supported in $B_\rho$. Hence $v\notin A_\rho$, and
$(1-\tau)u+\tau v\ne0$. Because the supports are disjoint, every integral in
$\Phi$ splits, and
\begin{equation}\label{split}
\Phi(au+bv_\varepsilon)=\Phi(au)+\Phi(bv_\varepsilon),\qquad
\|au+bv_\varepsilon\|^p=a^p+b^p\|v_\varepsilon\|^p\qquad(u\in A_\rho,\ a,b\ge0).
\end{equation}
Set $\lambda'=\sup_{A_\rho}\Rg<\lambda$. For $u\in A_\rho$,
$\Qg(u)-\lambda|u|_p^p\le(1-\lambda/\lambda')\Qg(u)\le-\kappa<0$, where
$\kappa=(\lambda/\lambda'-1)(1-\gamma/\Hg)$. Hence $\Phi(au)\le-\frac{\kappa}{p}a^p\le0$.

Every point of $X$ has the form $au+bv_\varepsilon$ with $a,b\ge0$ and
$u\in A_\rho$. By \eqref{split},
\[
\sup_X\Phi\le\sup_{b\ge0}\Phi(bv_\varepsilon)<\cg .
\]
On the first part of $A$, $\Phi\le0$. On the second part, $a^p+b^p\|v_\varepsilon\|^p=R^p$.
Either $a^p\ge R^p/2$, in which case $\Phi\le-\frac{\kappa}{2p}R^p+\cg$, or
$b\|v_\varepsilon\|\ge R/2^{1/p}$, in which case
$\Phi\le\Phi(bv_\varepsilon)\to-\infty$ uniformly. So $\sup_A\Phi\le0$ for large
$R$. For $w\in B_0$, $\Qg(w)-\lambda|w|_p^p\ge(1-\lambda/\lambda_{k+1}(\gamma))(1-\gamma/\Hg)$,
which gives $\inf_B\Phi>0$ for small $r<R$. Theorem~\ref{thm:link} yields
$c\in[\inf_B\Phi,\sup_X\Phi]\subset(0,\cg)$, and Proposition~\ref{prop:PS}
shows that $c$ is a critical value.

In both cases the critical point $u$ satisfies $0<\Phi(u)<\cg$, so $u\ne0$.
This proves Theorems~\ref{thm:main} and~\ref{thm:pert}. Corollary~\ref{cor:p2}
follows from $\gs(N,2)=N(N-4)/4$. \qed

\section{Remarks and open problems}\label{sec:remarks}

\paragraph{1. Role of $s$.}
The threshold $\gs$ depends only on $N$ and $p$. The weight $|x|^{-s}$ enters
the truncation errors only through $\delta_\gamma=\frac{\ps}p\alpha_\gamma>\alpha_\gamma$,
which is never the dominant error.

\paragraph{2. Optimality.}
For $p=2$ and $0<\lambda<\lambda_1(\gamma)$, Jannelli's Pohozaev argument shows
that the threshold is sharp in balls~\cite{Jannelli}. For $p\ne2$, and for
$\lambda$ above $\lambda_1(\gamma)$, we do not know whether existence for all
$\lambda$ in a gap fails when $\gs<\gamma<\Hg$.

\paragraph{3. The resonant case $\lambda=\lambda_k(\gamma)$.}
When $\lambda=\lambda_k(\gamma)<\lambda_{k+1}(\gamma)$, the set $A_\rho$ only
satisfies $\sup_{A_\rho}\Rg\le\lambda+e(\rho)$. The cutoff error $e(\rho)$
then produces a positive contribution on the cone, of order
$e(\rho)^{\theta}$ with $\theta=(N-s)/(p-s)$. This must be balanced against
the bubble, now truncated at scale $\rho\gg\varepsilon$. For $\gamma=0$ and
$s=0$, Degiovanni and Lancelotti~\cite{DL09} control $e(\rho)\lesssim\rho^{N-p}$
using $L^\infty$ bounds on a compact index-$k$ set of the sublevel; this leads
to their condition $N^2/(N+1)>p^2$. With a Hardy potential, eigenfunctions
behave like $|x|^{-a_-(\gamma)}$ at the origin. If one had a compact
symmetric set of index $k$ in $\{\Rg\le\lambda_k(\gamma)\}$ with uniform bounds
$|u|\le C|x|^{-a_-}$ and $|\nabla u|\le C|x|^{-a_--1}$ near $0$, then
$e(\rho)\lesssim\rho^{\alpha_-}$ with $\alpha_-:=N-p(a_-+1)>0$. Optimizing
$\rho=\varepsilon^\kappa$ would then give existence under
\[
\frac{p}{\theta\,\alpha_-}+\frac{p}{\alpha_\gamma}<1 .
\]
For $\gamma=s=0$ this is exactly $N^2/(N+1)>p^2$. The missing ingredient is the
weighted regularity of such a set. The construction in~\cite{DL09} relies on the
convexity of $u\mapsto\int|\nabla u|^p$, and this convexity is not available
for $\Qg$ when $p\ne2$. We leave this case open.

\paragraph{4. Multiplicity.}
Combining the present estimates with the pseudo-index argument
of~\cite{PereraZou,PSY16} should give bifurcation from each
$\lambda_k(\gamma)$. This, too, requires uniform control of all minimax levels
below $\cg$.

\section*{Declarations}
\noindent\textbf{Conflict of interest.} The author declares no conflict of interest.

\noindent\textbf{Data availability.} No data were generated or analysed in this study.


\end{document}